\documentclass[11pt,a4paper]{article}
\usepackage{amsmath,amssymb,amsthm}
\usepackage[margin=1in]{geometry}
\usepackage{microtype}
\usepackage{tikz}
\PassOptionsToPackage{hyphens}{url}
\usepackage[hidelinks]{hyperref}
\allowdisplaybreaks

\newtheorem{theorem}{Theorem}[section]
\newtheorem{lemma}[theorem]{Lemma}
\newtheorem{corollary}[theorem]{Corollary}
\newtheorem{conjecture}[theorem]{Conjecture}
\theoremstyle{definition}

\newtheorem{problem}[theorem]{Problem}
\theoremstyle{remark}

\title{Rainbow Independent Sets in Cycles and Graphs of Maximum Degree Two}
\author{Xinmin Hou$^{a,b}$,\,\, Tongchang Miao$^a$\\
\small $^{a}$ School of Mathematical Sciences\\
\small University of Science and Technology of China, Hefei, Anhui 230026, China.\\
\small$^b$ Hefei National Laboratory\\
\small University of Science and Technology of China, Hefei 230088, Anhui, China\\
\small Email: xmhou@ustc.edu.cn (X. Hou),  fa1247@mail.ustc.edu.cn (T. Miao)}
\date{}

\begin{document}

\maketitle

\begin{abstract}
For an indexed family $(I_1,\dots,I_k)$ of independent sets in a finite simple
graph $G$, a rainbow independent set of size $m$ consists of $m$ distinct,
pairwise nonadjacent vertices, each chosen from $I_i$ for a different index
$i\in\{1,\dots,k\}$. For integers $1\le m\le n$ and a graph $G$, let $f_G(n,m)$ denote the smallest
integer $k$ such that every family of $k$ independent sets of size $n$ in $G$
has a rainbow independent set of size $m$. For a graph class $\mathcal{C}$, let
$f_{\mathcal{C}}(n,m)$ be the supremum of $f_G(n,m)$ over all $G\in\mathcal{C}$. 
Aharoni, Briggs, Kim, and Kim (JGT, 2023) conjectured that $f_{C_t}(n,n)=n$ for all integers $n\ge 1$ and
$t\ge 2n+1$, where $C_t$ denotes the cycle of length $t$.
In this paper, we first confirm this conjecture.
Using this result, we
also prove another conjecture of theirs, showing that
$f_{\mathcal{D}(2)}(n,n-1)=n-1$ for every integer $n\ge 2$, where
$\mathcal{D}(2)$ denotes the class of finite simple graphs with maximum degree
at most two. 
\end{abstract}

\section{Introduction}\label{sec:intro}

Hall's problem of distinct representatives~\cite{Hall1935} concerns choosing one
representative from each of several given sets so that the chosen representatives
are pairwise distinct. Now let $G$ be a finite simple graph, and let
$(I_1,\dots,I_k)$ be an indexed family of independent sets in $G$. These sets may
overlap or even be identical. Following Aharoni, Briggs, Kim, and
Kim~\cite{ABKK2023}, a \emph{rainbow independent set} of size $m$ consists of $m$
distinct, pairwise nonadjacent vertices, each chosen from $I_i$ for a different
index $i\in\{1,\dots,k\}$. We refer to the indices $1,\dots,k$ as \emph{colors};
when $m=k$, each color is used exactly once.

This notion arises directly from rainbow matchings. In the line graph $L(H)$ of
a graph $H$, two vertices are adjacent if and only if the corresponding edges of
$H$ share an endpoint. Matchings in $H$ therefore correspond one-to-one to
independent sets in $L(H)$. Given an indexed family $(M_1,\dots,M_k)$ of matchings in $H$, where
the same edge may belong to several matchings, a \emph{rainbow matching} of size
$m$ is a matching of $m$ edges, each chosen from $M_i$ for a different index
$i\in\{1,\dots,k\}$; it corresponds to a rainbow independent set of size $m$ in
$L(H)$. Extending a theorem of
Drisko~\cite{Drisko1998}, Aharoni and Berger~\cite[Theorem~4.1 and
Remark~4.2]{AharoniBerger2009} proved that in any bipartite graph, every family
of $2n-1$ matchings of size $n$ has a rainbow matching of size $n$. 

The required number of colors changes when one varies either the host graph or
the size of the desired rainbow matching. Aharoni, Briggs, Kim, and
Kim~\cite[Theorem~1.9]{ABKK2021} proved that for $n\ge 3$, every family of
$3n-3$ matchings of size $n$ in any graph has a rainbow matching of size $n$.
In bipartite multigraphs, Bar\'at, Gy\'arf\'as, and
S\'ark\"ozy~\cite[Theorem~2]{BaratGyarfasSarkozy2017} studied how many matchings
of size $n$ are needed to guarantee a rainbow matching of size $n-r$
($1\le r<n$); in particular, when $n\ge 2$, $\lfloor 3n/2\rfloor-2$ matchings
suffice for a rainbow matching of size $n-1$.

Returning to rainbow independent sets, fix integers $1\le m\le n$. For
a graph $G$, Aharoni et al.~\cite{ABKK2023} defined $f_G(n,m)$ as the
smallest integer $k$ such that
every family of $k$ independent sets of size $n$ in $G$ has a rainbow
independent set of size $m$. For a graph class $\mathcal{C}$, they further set
\[
  f_{\mathcal{C}}(n,m)=\sup\{\,f_G(n,m) : G\in\mathcal{C}\,\}.
\]
Aharoni et al.~\cite[Theorems~3.18 and~4.1]{ABKK2023} determined
$f_{\mathcal{C}}(n,m)$ for several graph classes. For the class of
$K_r$-free graphs ($r\ge 2$), its value is the Ramsey number $R(r,m)$,
and for the class of $k$-colorable graphs ($k\ge 1$), it is $k(m-1)+1$.
We will also use their result for chordal graphs.

\begin{theorem}[Theorem~3.20 in \cite{ABKK2023}]\label{thm:chordal}
Let $\mathcal{T}$ be the class of chordal graphs. Then
\[
  f_{\mathcal{T}}(n,m)=m
\]
for all integers $1\le m\le n$.
\end{theorem}

Since the $m$ vertices of a rainbow independent set use $m$ distinct colors,
we always have
\begin{equation}\label{Lowerbound}
  f_G(n,m)\ge m.
\end{equation}
It is natural to ask when equality holds in~\eqref{Lowerbound}.
By Theorem~\ref{thm:chordal}, equality holds for every forest.
In particular, if $P$ is a path on $2n$ vertices with $n\ge 2$, then
$f_P(n,n)=n$. However, when we join the endpoints of $P$ to form
the cycle $C_{2n}$, equality no longer holds.

Indeed, the two bipartition classes $A$ and $B$ of $C_{2n}$ are the only
independent sets of size $n$. Since $A\cap B=\varnothing$, any
rainbow independent set of size $n$ must equal $A$ or $B$; thus a family
consisting of $n-1$ copies of $A$ and $n-1$ copies of $B$ has no rainbow
independent set of size $n$. Conversely, in any family of $2n-1$ independent
sets of size $n$ in $C_{2n}$, at least one of $A$ and $B$ appears at least $n$
times, yielding a rainbow independent set of size $n$. As noted
in~\cite[Theorem~1.4]{AharoniKotlarZiv2018}, ~\cite[Example~2.2]{ABKK2023}, and~\cite[Proposition~1]{MGHLY2022}, this gives
\[
  f_{C_{2n}}(n,n)=2n-1.
\]
What happens to $f_{C_t}(n,n)$ when $t\ge 2n+1$?

Aharoni et al.~\cite{ABKK2023} proposed the following conjecture.
\begin{conjecture}[Conjecture~2.9 in \cite{ABKK2023}]\label{CONJ:C_t}
$f_{C_t}(n,n)=n$ for all integers $n\ge 1$ and $t\ge 2n+1$.    
\end{conjecture}
Lv and Lu~\cite{LvLu2021} proved the case $t=2n+1$.
\begin{theorem}[Theorem~1 in \cite{LvLu2021}]\label{THM:Lu_Lv21}
For every integer $n\ge 1$,
\[
  f_{C_{2n+1}}(n,n)=n.
\]
\end{theorem}
Ma, Hou, Gao, Liu, and
Yin~\cite[Theorems~1.6 and~1.7]{MGHLY2022} made further progress in two
directions. They proved that
\[
  f_{C_t}(n,n)=n \qquad \text{for all } t>\frac{n^2}{3}+\frac{44n}{9},
\]
and also verified Conjecture~\ref{CONJ:C_t} for all $t\ge 2n+1$ in their
\emph{$2$-jump} case, where with the vertices of $C_t$ labeled by $\mathbb{Z}_t$
in cyclic order, each set has the form $\{a,a+2,\dots,a+2(n-1)\}$ for some
$a\in\mathbb{Z}_t$. Our first result confirms Conjecture~\ref{CONJ:C_t}
in full.

\begin{theorem}\label{thm:cris}
For all integers $n\ge 1$ and $t\ge 2n+1$, every family of $n$ independent sets
of size $n$ in the cycle $C_t$ has a rainbow independent set of size $n$.
Equivalently, $f_{C_t}(n,n)=n$.
\end{theorem}

Aharoni et al.~\cite{ABKK2023} also studied rainbow independent
sets in the class $\mathcal{D}(2)$ of finite simple graphs with maximum degree
at most $2$, motivated by a conjecture of Aharoni and Berger on full rainbow
matchings. Whereas~\cite[Theorem~4.1]{AharoniBerger2009} uses $2q-1$ matchings of size $q$
to guarantee a rainbow matching of size $q$, a \emph{full rainbow matching} of a
family of $q$ matchings is a rainbow matching of size $q$, containing one edge
from each matching in the family. Aharoni and
Berger~\cite[Conjecture~2.4]{AharoniBerger2009} conjectured that in any
bipartite graph, every family of $q$ matchings of size $q+1$ has a full rainbow
matching. For sufficiently large $q$, Munh\'a Correia, Pokrovskiy, and
Sudakov~\cite{MCPS2023} proved that matchings of size $q+O(q^{3/4})$ in
bipartite multigraphs, and of size $q+O(q^{15/16})$ in general multigraphs,
suffice. On the class $\mathcal{D}(2)$, since $C_{2n}\in\mathcal{D}(2)$ for
$n\ge 2$, we have $f_{\mathcal{D}(2)}(n,n)\ge 2n-1$; indeed, Aharoni et al.~\cite[Theorem~5.2]{ABKK2023} proved that
\[
  f_{\mathcal{D}(2)}(n,n)=2n-1 \qquad \text{for all } n\ge 1.
\]
The upper bound also follows from Kim and Lew's theorem on claw-free
graphs~\cite[Theorem~1.9]{KimLew2022}, since every graph in
$\mathcal{D}(2)$ is claw-free.

\begin{samepage}
For $m=n-1$, Aharoni et al.~\cite{ABKK2023} proposed the following conjecture.
\begin{conjecture}[Conjecture~2.14 in \cite{ABKK2023}]\label{CONJ:D2}
For every integer $n\ge 2$,
\[
  f_{\mathcal{D}(2)}(n,n-1)=n-1.
\]
\end{conjecture}
\end{samepage}

Ma et al.~\cite[Theorem~1.4]{MGHLY2022}
proved Conjecture~\ref{CONJ:D2} directly for $2$-regular graphs of
order $2n-1$ or $2n$, which may have many cycle components. Assuming
Conjecture~\ref{CONJ:C_t}, they further deduced Conjecture~\ref{CONJ:D2}
for all graphs in $\mathcal{D}(2)$ with at most four even-cycle
components~\cite[Theorem~1.5]{MGHLY2022}. Their argument
in~\cite[Section~3]{MGHLY2022} eliminates paths, odd cycles, and some even
cycles, while the bound of four arises when assigning colors to the remaining
even cycles. In~\cite[Section~6]{MGHLY2022}, they asked whether
Conjecture~\ref{CONJ:C_t} implies Conjecture~\ref{CONJ:D2} without any
restriction on the number of even-cycle components. Our second result
answers this question affirmatively and confirms Conjecture~\ref{CONJ:D2}
in full.

\begin{theorem}\label{thm:d2}
For every integer $n\ge 2$ and every graph $G\in\mathcal{D}(2)$, every family of
$n-1$ independent sets of size $n$ in $G$ has a rainbow independent set of size
$n-1$. Equivalently, $f_{\mathcal{D}(2)}(n,n-1)=n-1$.
\end{theorem}

Combining Theorem~\ref{thm:d2} with~\cite[Theorem~5.2]{ABKK2023} determines
$f_{\mathcal{D}(2)}(n,m)$ for all $1\le m\le n$,
confirming~\cite[Conjecture~5.3]{ABKK2023} for $\mathcal{D}(2)$ (see
also~\cite[Remark~5.4]{ABKK2023}).

\begin{corollary}\label{cor:d2-full}
For all integers $1\le m\le n$,
\[
  f_{\mathcal{D}(2)}(n,m)=
  \begin{cases}
    m, & \text{if } m<n,\\
    2n-1, & \text{if } m=n.
  \end{cases}
\]
\end{corollary}

Indeed, for $1\le m<n$, retaining $m+1$ vertices from each of $m$ given
independent sets of size $n$ and applying Theorem~\ref{thm:d2} with $n$
replaced by $m+1$ gives $f_{\mathcal{D}(2)}(n,m)\le m$, and hence
$f_{\mathcal{D}(2)}(n,m)=m$ since $f_{\mathcal{D}(2)}(n,m)\ge m$.

In Section~\ref{sec:proofs}, we prove Theorems~\ref{thm:cris} and~\ref{thm:d2}.
In Section~\ref{sec:related}, we make a few remarks on a problem posed by
Aharoni et~al.~\cite{ABKK2023} concerning rainbow independent sets in graphs
of bounded maximum degree.

\section{Proofs of the Main Results}\label{sec:proofs}

Throughout the rest of the paper, we write $[k]:=\{1,\dots,k\}$ for each
positive integer $k$, and for a vertex subset $U$ of a graph $G$ we write
$G[U]$ for the subgraph of $G$ induced by $U$.

\subsection{Proof of Theorem~\ref{thm:cris}}\label{subsec:proof-cris}

We prove Theorem~\ref{thm:cris} by induction on $e:=t-2n\ge 1$, showing for
each fixed $e\ge 1$ that $f_{C_{2n+e}}(n,n)=n$ holds for all $n\ge 1$. The base
case $e=1$ holds for all $n\ge 1$ by Theorem~\ref{THM:Lu_Lv21}. For the inductive
step, fix $e\ge 1$ and assume that $f_{C_{2m+e}}(m,m)=m$ for every integer
$m\ge 1$. Let $n\ge 1$ and $t:=2n+e+1\ge 2n+2$; we need to show that
$f_{C_t}(n,n)=n$. This is immediate when $n=1$, so assume $n\ge 2$.
Let $(I_1,\dots,I_n)$ be a family of $n$ independent sets of size $n$ in $C_t$.
Fix an orientation of $C_t$, label an arbitrary vertex of $I_1$ as $0$, and
from $0$ label the next $n$ vertices along the orientation as $1,\dots,n$ and
the next $n$ vertices in the opposite direction as $-1,\dots,-n$. Since
$t\ge 2n+2$, these $2n+1$ vertices $-n,\dots,n$ are pairwise distinct.

To motivate the general argument, we first show that if at most one index
$i\in[n]$ satisfies $\{-1,1\}\subseteq I_i$ or $\{-2,0,2\}\subseteq I_i$, then
we can choose a representative for one color inside $\{-1,0,1\}$ and
representatives for the remaining $n-1$ colors outside $\{-1,0,1\}$, completing
the inductive step. Indeed, under this condition, let $a\in[n]$ be the unique
index with $\{-1,1\}\subseteq I_a$ or $\{-2,0,2\}\subseteq I_a$ if such an
index exists, and let $a:=1$ otherwise; since $0\in I_1$, we have either
$0\in I_a$ or $\{-1,1\}\subseteq I_a$. Delete $\{-1,0,1\}$ from $C_t$ and add
an edge between $-2$ and $2$ to obtain a cycle $C'$ of length
$t-3=2(n-1)+e\ge 3$. Consider any $i\in[n]\setminus\{a\}$, for which neither
$\{-1,1\}$ nor $\{-2,0,2\}$ is contained in $I_i$. We check in two cases that
$I_i\setminus\{-1,0,1\}$ contains at least $n-1$ vertices that are pairwise
nonadjacent in $C'$:
\begin{itemize}
\item If $\{-2,2\}\subseteq I_i$, then by independence $I_i$ contains neither
$-1$ nor $1$, and since $\{-2,0,2\}\not\subseteq I_i$ it does not contain $0$
either; hence $I_i\setminus\{-1,0,1\}=I_i$ has size $n$, and removing one of
$-2$ and $2$ leaves $n-1$ vertices pairwise nonadjacent in $C'$.
\item If $\{-2,2\}\not\subseteq I_i$, then since $\{-1,1\}\not\subseteq I_i$
and $I_i$ is independent, we have $|I_i\cap\{-1,0,1\}|\le 1$; hence
$I_i\setminus\{-1,0,1\}$ has at least $n-1$ vertices, which remain pairwise
nonadjacent in $C'$ because $\{-2,2\}\not\subseteq I_i$.
\end{itemize}
Retaining $n-1$ such vertices for each $i\in[n]\setminus\{a\}$ and applying the
inductive hypothesis to $C'$ with $m=n-1$ yields a rainbow independent set
$R_1$ of size $n-1$ in $C'$ for the colors in $[n]\setminus\{a\}$. Since $-2$
and $2$ are adjacent in $C'$, at most one of them belongs to $R_1$, so in $C_t$
at most one of $-1$ and $1$ has a neighbor in $R_1$. For color $a$, let $v:=0$
if $0\in I_a$, and otherwise choose $v\in\{-1,1\}\subseteq I_a$ with no
neighbor in $R_1$; then $R_1\cup\{v\}$ is a rainbow independent set of size $n$
for $(I_1,\dots,I_n)$ in $C_t$.

Now suppose $n\ge 3$ and at least two indices $i\in[n]$ satisfy
$\{-1,1\}\subseteq I_i$ or $\{-2,0,2\}\subseteq I_i$. We then expand
$\{-1,0,1\}$ to $\{-2,-1,0,1,2\}$: if at most two indices $i\in[n]$ satisfy
$\{-2,0,2\}\subseteq I_i$ or $\{-3,-1,1,3\}\subseteq I_i$, we can choose
representatives for two colors inside $\{-2,-1,0,1,2\}$ and for the remaining
$n-2$ colors outside $\{-2,-1,0,1,2\}$. In general, for each integer
$0\le r\le n$, set
\[
  P_r:=\{-r,-r+2,\dots,r\}
\]
(so $P_0=\{0\}$ and $|P_r|=r+1$), and for each integer $0\le r\le n-1$, set
\[
  F_r:=\{\,i\in[n] : P_r\subseteq I_i \text{ or } P_{r+1}\subseteq I_i\,\}.
\]
We check whether $|F_r|\le r$ for $r=1,\dots,n-1$ in turn, expanding
$\{-r,\dots,r\}$ until we reach the smallest $k\in[n-1]$ with $|F_k|\le k$
(if such a $k$ exists); having both $|F_{k-1}|\ge k$ and $|F_k|\le k$ then
allows us to choose representatives for $k$ colors inside $\{-k,\dots,k\}$ and
for the remaining $n-k$ colors outside $\{-k,\dots,k\}$.

If $|F_r|>r$ for every $r\in[n-1]$, then in particular $|F_{n-1}|=n$, so every
$i\in[n]$ satisfies $P_{n-1}\subseteq I_i$ or $P_n\subseteq I_i$. Since
$|P_n|=n+1>n=|I_i|$, no $I_i$ can contain $P_n$; as $|P_{n-1}|=n$, it follows
that $I_i=P_{n-1}$ for every $i\in[n]$. Assigning the $n$ vertices of $P_{n-1}$
bijectively to the $n$ colors yields a rainbow independent set of size $n$ in
$C_t$.

\begin{figure}[ht]
\centering
\begin{tikzpicture}[
  vnode/.style={circle, draw=black, fill=white, inner sep=0pt, minimum size=5.2pt, line width=0.7pt},
  box/.style={draw=black, densely dashed, rounded corners=2pt, line width=0.6pt}
]
  \draw[line width=0.7pt] (-102:1.60) arc (-102:102:1.60);
  \draw[line width=0.7pt] (102:1.60) arc (102:163:1.60);
  \draw[line width=0.7pt] (197:1.60) arc (197:258:1.60);
  \foreach \ang in {172, 180, 188} {
    \fill (\ang:1.60) circle (0.85pt);
  }

  \node[vnode] (vm3) at (102:1.60) {};
  \node[vnode] (vm2) at (64:1.60) {};
  \node[vnode] (vm1) at (32:1.60) {};
  \node[vnode] (v0)  at (0:1.60) {};
  \node[vnode] (vp1) at (-32:1.60) {};
  \node[vnode] (vp2) at (-64:1.60) {};
  \node[vnode] (vp3) at (-102:1.60) {};

  \draw[dashed, line width=0.7pt] (vm3) -- (vp3);

  \node[font=\small] at (102:1.98) {$-3$};
  \node[font=\small] at (64:1.98)  {$-2$};
  \node[font=\small] at (32:1.98)  {$-1$};
  \node[font=\small] at (0:1.94)   {$0$};
  \node[font=\small] at (-32:1.98) {$1$};
  \node[font=\small] at (-64:1.98) {$2$};
  \node[font=\small] at (-102:1.98) {$3$};

  \draw[box] (0.38, -2.04) rectangle (2.24, 2.04);

  \draw[->, line width=0.65pt, rounded corners=4pt] (1.30, -2.10) |- (1.90, -2.48);
  \node[font=\small, anchor=west] at (1.95, -2.48) {$B$ ($2$ colors assigned)};

  \draw[->, line width=0.65pt] (-1.12, -1.32) -- (-1.42, -2.20);
  \node[font=\small] at (-1.45, -2.48) {$C'$ ($n-2$ colors assigned)};
\end{tikzpicture}
\caption{An illustration of $B$ and $C'$ for $k=2$.}
\label{fig:cycle-contraction}
\end{figure}
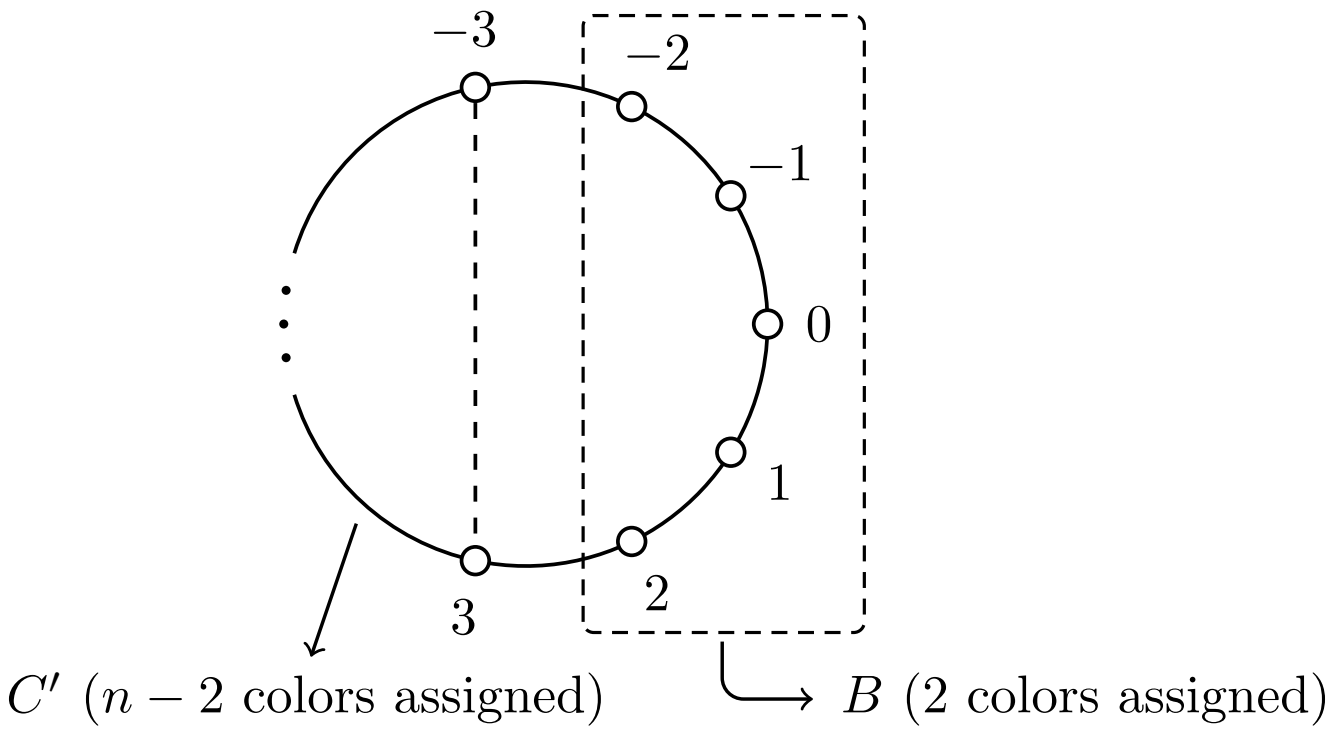

Assume now that $|F_r|\le r$ for some $r\in[n-1]$, and let $k\in[n-1]$ be the
smallest such integer. Set $B:=\{-k,-k+1,\dots,k\}$. Since
$P_{k-1}\subseteq P_{k+1}$, any set containing $P_k$ or $P_{k+1}$ also contains
$P_{k-1}$ or $P_k$, and thus $F_k\subseteq F_{k-1}$. Moreover,
$|F_{k-1}|\ge k$: for $k\ge 2$ this holds by the minimality of $k$, while for
$k=1$ we have $P_0=\{0\}\subseteq I_1$ and hence $1\in F_0$. We can therefore
choose a subset $S\subseteq[n]$ satisfying
\[
  F_k\subseteq S\subseteq F_{k-1} \qquad \text{and} \qquad |S|=k.
\]
Delete $B$ from $C_t$ and add an edge between $-k-1$ and $k+1$; since
$t=2n+e+1$ and $1\le k\le n-1$, the remaining $t-(2k+1)=2(n-k)+e\ge 3$ vertices
form a cycle $C'$ (see Figure~\ref{fig:cycle-contraction}).

\begin{lemma}\label{lem:outside-retain}
For every color $i\in[n]\setminus F_k$, the set $I_i\setminus B$ contains at
least $n-k$ vertices that are pairwise nonadjacent in $C'$.
\end{lemma}

\begin{proof}
In the $(2k+1)$-vertex path $C_t[B]$, the unique independent set of size $k+1$
is $P_k$. Since $i\notin F_k$, we have $P_k\not\subseteq I_i$, and therefore
$|I_i\cap B|\le k$. Note also that the only edge of $C'$ not present in $C_t$
is the edge between $-k-1$ and $k+1$. We distinguish two cases:
\begin{itemize}
\item If $|I_i\cap B|=k$, then $I_i$ cannot contain both $-k-1$ and $k+1$.
Indeed, if $\{-k-1,k+1\}\subseteq I_i$, then by independence $I_i$ contains
neither $-k$ nor $k$, so $I_i\cap B$ lies in the $(2k-1)$-vertex path
$C_t[\{-k+1,\dots,k-1\}]$; the unique independent set of size $k$ in this path
is $P_{k-1}$, whence $I_i\cap B=P_{k-1}$ and $P_{k+1}\subseteq I_i$,
contradicting $i\notin F_k$. Thus $I_i\setminus B$ has size $n-k$ and its
vertices are pairwise nonadjacent in $C'$.
\item If $|I_i\cap B|<k$, then $|I_i\setminus B|\ge n-k+1$; even if both $-k-1$
and $k+1$ lie in $I_i\setminus B$, removing one of them leaves at least $n-k$
vertices that are pairwise nonadjacent in $C'$.\qedhere
\end{itemize}
\end{proof}

\begin{lemma}\label{lem:inside-fill}
For each $u\in\{-k,k\}$, the family $(I_i\cap(B\setminus\{u\}))_{i\in S}$ has a
rainbow independent set of size $k$ in $C_t$.
\end{lemma}

\begin{proof}
Write the $2k$ vertices of $B\setminus\{u\}$ in order along $C_t[B]$ as
$w_1,w_2,\dots,w_{2k}$. For each color $i\in S\subseteq F_{k-1}$, we have
$P_{k-1}\subseteq I_i$ or $P_k\subseteq I_i$. Removing $u$ from $P_{k-1}$ and
$P_k$ gives $\{w_1,w_3,\dots,w_{2k-1}\}$ and $\{w_2,w_4,\dots,w_{2k}\}$ (in
some order), so $I_i\cap(B\setminus\{u\})$ contains a set $J_i$ of size $k$
equal to one of these two sets. Adding an edge between $-k$ and $k$ to $C_t[B]$
produces an odd cycle $C^\ast$ of length $2k+1$. Since the added edge is
incident to $u$ and $J_i\subseteq B\setminus\{u\}$, each $J_i$ remains an
independent set of size $k$ in $C^\ast$. Since $|S|=k$, applying
Theorem~\ref{THM:Lu_Lv21} to $(J_i)_{i\in S}$ on $C^\ast$ yields a rainbow
independent set of size $k$ in $C^\ast$, whose vertices all lie in
$B\setminus\{u\}$ and are pairwise nonadjacent in $C_t$ as well.
\end{proof}

We now choose representatives first outside $B$ and then inside $B$. Since
$F_k\subseteq S$, every color $i\in[n]\setminus S$ satisfies
$i\notin F_k$, so by Lemma~\ref{lem:outside-retain} we can choose a subset
$I'_i\subseteq I_i\setminus B$ of size $n-k$ that is independent in $C'$. Since
$|S|=k$, applying the inductive hypothesis with $m=n-k$ to
$(I'_i)_{i\in[n]\setminus S}$ on the cycle $C'$ of length $2(n-k)+e$ yields a
rainbow independent set $R_1$ of size $n-k$ in $C'$, which is also independent
in $C_t$. Because $-k-1$ and $k+1$ are adjacent in $C'$, at most one of them
belongs to $R_1$. Let $u:=-k$ if $-k-1\in R_1$, let $u:=k$ if $k+1\in R_1$, and
choose $u\in\{-k,k\}$ arbitrarily otherwise. By Lemma~\ref{lem:inside-fill},
the family $(I_i\cap(B\setminus\{u\}))_{i\in S}$ has a rainbow independent set
$R_2$ of size $k$ in $C_t$. In $C_t$, the only edges between $B$ and
$V(C_t)\setminus B$ are $\{-k-1,-k\}$ and $\{k,k+1\}$, and by the choice of $u$
neither edge joins a vertex of $R_1$ to a vertex of $R_2$. Thus $R_1\cup R_2$
is a rainbow independent set of size $n$ for $(I_1,\dots,I_n)$ in $C_t$. This
completes the inductive step and proves Theorem~\ref{thm:cris}.

\subsection{Proof of Theorem~\ref{thm:d2}}\label{subsec:proof-d2}

Let $n\ge 2$ and $G\in\mathcal{D}(2)$, and let $(I_1,\dots,I_{n-1})$ be a
family of $n-1$ independent sets of size $n$ in $G$. Every connected component
of $G$ is a path or a cycle, and each even-cycle component has length $2k$ for
some integer $k\ge 2$. We say that a color $i\in[n-1]$ \emph{fills} an
even-cycle component $C$ of length $2k$ if $|I_i\cap V(C)|=k$; by independence,
$I_i\cap V(C)$ is then one of the two bipartition classes of $C$.

To prove Theorem~\ref{thm:d2}, we partition $[n-1]$ into three disjoint sets
$A_1,A_2,A_3$ and assign each color to a connected component of $G$ so that
representatives for the colors assigned to each component can be chosen
independently within that component. We construct $A_1,A_2,A_3$ as follows:
\begin{itemize}
\item Initially set $A_1:=\varnothing$ and mark all connected components of $G$
as unprocessed. Whenever there is an unprocessed even-cycle component $C$ of
length $2k$ such that one of its two bipartition classes is contained in $I_i$
for at least $k$ colors $i\in[n-1]\setminus A_1$, choose $k$ such colors, add
them to $A_1$, assign them to $C$ with the $k$ vertices of that bipartition
class taken bijectively as their representatives, and mark $C$ as processed.
Repeat this step until no such unprocessed even-cycle component remains, and
let $G'$ be the subgraph consisting of all unprocessed components of $G$.
\item Let $A_2$ be the set of colors in $[n-1]\setminus A_1$ that fill at least
two distinct even-cycle components of $G'$.
\item Let $A_3:=([n-1]\setminus A_1)\setminus A_2$ be the set of remaining
colors, namely those colors in $[n-1]\setminus A_1$ that fill at most one
even-cycle component of $G'$.
\end{itemize}

Let $m:=(n-1)-|A_1|=|A_2\cup A_3|$. If $m=0$, then $A_1=[n-1]$, and the
representatives already chosen in the processed components form a rainbow
independent set of size $n-1$ in $G$; assume henceforth that $m\ge 1$. Each
processed component $C$ of length $2k$ contributes $k$ colors to $A_1$ and
satisfies $|I_i\cap V(C)|\le k$ for every $i\in A_2\cup A_3$. Summing over all
processed components gives $|I_i\setminus V(G')|\le |A_1|$, so every
$i\in A_2\cup A_3$ satisfies
\begin{equation}\label{eq:gprime-size}
  |I_i\cap V(G')|\ge n-|A_1|=m+1.
\end{equation}
Moreover,
on every even-cycle component $C$ of length $2k$ in $G'$, each of the two
bipartition classes of $C$ is contained in $I_i$ for at most $k-1$ colors
$i\in A_2\cup A_3$, so at most $2(k-1)$ colors in $A_2\cup A_3$ fill $C$. We
now assign the colors in $A_2\cup A_3$ to components of $G'$ in three steps.

\begin{figure}[ht]
\centering
\begin{tikzpicture}[
  cnode/.style={circle, draw=black, fill=black, inner sep=0pt, minimum size=4.8pt},
  snode/.style={circle, draw=black, fill=white, inner sep=0pt, minimum size=5.2pt, line width=0.7pt},
  box/.style={draw=black!65, dashed, rounded corners=2pt, line width=0.65pt}
]
  \node[font=\small] at (0, 2.85) {$A_2$};
  \node[font=\small] at (3.6, 2.85) {$U$};

  \node[cnode, label={[font=\small]left:$c_1$}] (c1) at (0, 1.85) {};
  \node[cnode, label={[font=\small]left:$c_2$}] (c2) at (0, 0.90) {};
  \node[cnode, label={[font=\small]left:$c_3$}] (c3) at (0, -0.35) {};

  \node[snode] (s1) at (3.6, 2.20) {};
  \draw[box] (3.20, 1.93) rectangle (4.00, 2.47);
  \node[font=\small, anchor=west] at (4.15, 2.20) {$O_1$ ($2k=4$)};

  \node[snode] (s2) at (3.6, 1.40) {};
  \draw[box] (3.20, 1.13) rectangle (4.00, 1.67);
  \node[font=\small, anchor=west] at (4.15, 1.40) {$O_2$ ($2k=4$)};

  \node[snode] (s3) at (3.6, 0.55) {};
  \node[snode] (s4) at (3.6, 0.05) {};
  \draw[box] (3.20, -0.22) rectangle (4.00, 0.82);
  \node[font=\small, anchor=west] at (4.15, 0.30) {$O_3$ ($2k=6$)};

  \node[snode] (s5) at (3.6, -0.80) {};
  \node[snode] (s6) at (3.6, -1.30) {};
  \draw[box] (3.20, -1.57) rectangle (4.00, -0.53);
  \node[font=\small, anchor=west] at (4.15, -1.05) {$O_4$ ($2k=6$)};

  \draw[line width=0.7pt] (c1) -- (s1);
  \draw[line width=0.7pt] (c1) -- (s2);
  \draw[line width=0.7pt] (c2) -- (s2);
  \draw[line width=0.7pt] (c2) -- (s3);
  \draw[line width=0.7pt] (c3) -- (s4);
  \draw[line width=0.7pt] (c3) -- (s5);
\end{tikzpicture}
\caption{An example of the bipartite graph $H$.}
\label{fig:bipartite-slots}
\end{figure}
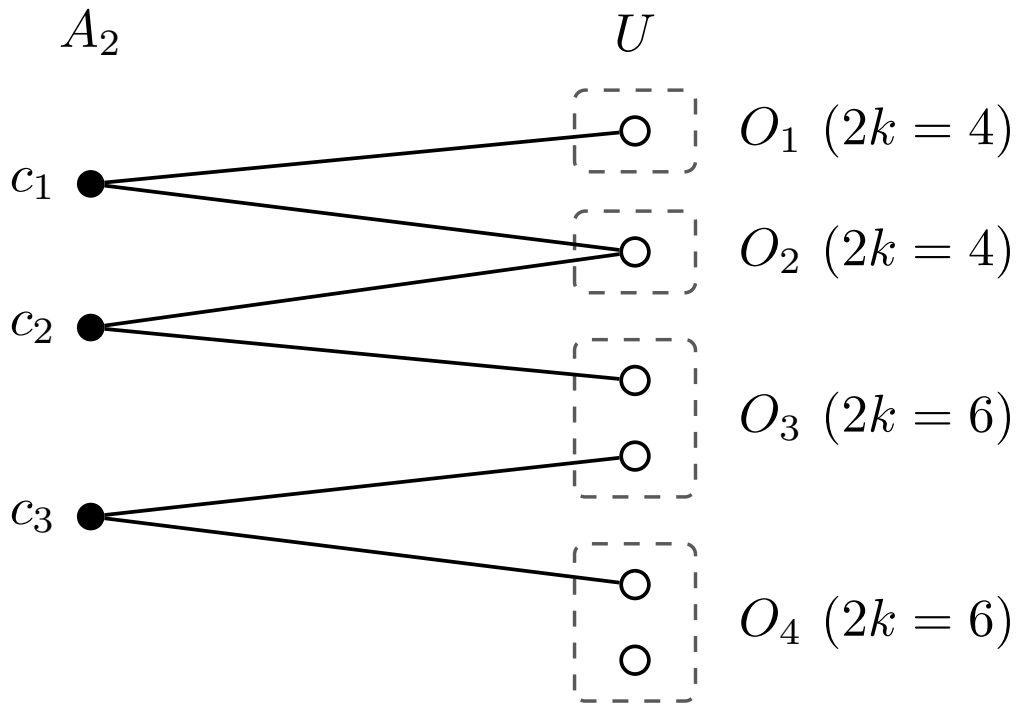

\textbf{Step 1.} We assign each color in $A_2$ to one of the even-cycle
components of $G'$ that it fills, so that every even-cycle component $C$ of
length $2k$ in $G'$ receives at most $k-1$ colors. For each color in $A_2$,
choose two distinct even-cycle components of $G'$ that it fills. Each
even-cycle component $C$ of length $2k$ in $G'$ is chosen by at most $2(k-1)$
colors in $A_2$; since $k-1\ge 1$, introduce a set $U_C$ of $k-1$ new vertices
associated with $C$ and distribute the colors that chose $C$ among the vertices
of $U_C$ so that each vertex in $U_C$ is paired with at most two of them. Let
$U$ be the disjoint union of $U_C$ over all even-cycle components $C$ of $G'$,
and form a bipartite graph $H$ with bipartition $(A_2,U)$ by joining each color
in $A_2$ to the two vertices in $U$ paired with it (see
Figure~\ref{fig:bipartite-slots}).

Because the two chosen components of each color in $A_2$ are distinct, its two
neighbors in $U$ lie in different sets $U_C$ and are therefore distinct; hence
$H$ is a simple bipartite graph in which every vertex in $A_2$ has degree $2$
and every vertex in $U$ has degree at most $2$. For every subset
$X\subseteq A_2$, there are $2|X|$ edges incident to $X$ and at most
$2|N_H(X)|$ edges incident to its neighborhood $N_H(X)$, so $|N_H(X)|\ge |X|$;
by Hall's theorem~\cite{Hall1935}, $H$ has a matching covering $A_2$. Assigning
each color in $A_2$ to the even-cycle component $C$ whose set $U_C$ contains
its matched neighbor in $U$ gives at most $k-1$ colors to each even-cycle
component $C$ of length $2k$ in $G'$.

\textbf{Step 2.} For each $i\in A_2\cup A_3$, let $J_i\subseteq I_i\cap V(G')$
be obtained from $I_i\cap V(G')$ by deleting one arbitrary vertex of
$I_i\cap V(C)$ for every even-cycle component $C$ of $G'$ filled by $i$. Then
$|J_i\cap V(C)|\le k-1$ for every $i\in A_2\cup A_3$ and every even-cycle
component $C$ of length $2k$ in $G'$, with equality whenever $i\in A_2$ was
assigned to $C$ in Step~1. Moreover, by the definition of $A_3$
and~\eqref{eq:gprime-size}, at most one vertex is deleted for each $i\in A_3$,
so $|J_i|\ge |I_i\cap V(G')|-1\ge m$ for every $i\in A_3$.

\textbf{Step 3.} We now greedily assign the colors in $A_3$ to the components
of $G'$. As long as there is an unassigned color $c\in A_3$, fewer than $m$
colors in $A_2\cup A_3$ have been assigned in $G'$ so far. By Step~2,
$|J_c|\ge m$, so there exists a connected component $Q$ of $G'$ such that
$|J_c\cap V(Q)|$ exceeds the number of colors currently assigned to $Q$. Among
all currently unassigned colors $i\in A_3$, choose one maximizing
$|J_i\cap V(Q)|$ (so $|J_i\cap V(Q)|\ge |J_c\cap V(Q)|$), and assign it to $Q$.
Repeat this step until all colors in $A_3$ are assigned.

At this point, all $m$ colors in $A_2\cup A_3$ have been assigned to connected
components of $G'$. Fix any connected component $Q$ of $G'$. If $Q$ is an even
cycle of length $2k$, then by Step~2 we have $|J_i\cap V(Q)|=k-1$ for every
$i\in A_2$ assigned to $Q$ in Step~1, and $|J_i\cap V(Q)|\le k-1$ for every
$i\in A_3$. Furthermore, by Step~3, the values $|J_i\cap V(Q)|$ for colors
$i\in A_3$ assigned to $Q$ are nonincreasing in the order of assignment. Since
Step~1 precedes Step~3, the values $|J_i\cap V(Q)|$ over all colors $i$
assigned to $Q$ are nonincreasing in the order of assignment. Now suppose that
$Q$ receives $r\ge 1$ colors in total, and let $i^\ast$ be the last color
assigned to $Q$:
\begin{itemize}
\item If $i^\ast\in A_3$, then $Q$ had $r-1$ assigned colors just before
$i^\ast$ was assigned in Step~3, so $|J_{i^\ast}\cap V(Q)|\ge r$ by Step~3.
\item If $i^\ast\in A_2$, then $Q$ is an even cycle of length $2k$ and all $r$
colors assigned to $Q$ came from Step~1; thus $r\le k-1$ by Step~1, and
$|J_{i^\ast}\cap V(Q)|=k-1\ge r$ by Step~2.
\end{itemize}
In either case, $|J_{i^\ast}\cap V(Q)|\ge r$, and hence $|J_i\cap V(Q)|\ge r$
for all $r$ colors $i$ assigned to $Q$.

We can now select representatives independently in each connected component $Q$
of $G'$ that receives $r\ge 1$ colors. For each color $i$ assigned to $Q$,
choose a subset $I'_i\subseteq J_i\cap V(Q)\subseteq I_i\cap V(Q)$ of size $r$.
If $Q$ is a path, then $Q$ is chordal, and hence Theorem~\ref{thm:chordal}
yields a rainbow independent set of size $r$ for these $r$ sets.
If $Q$ is an odd cycle, the existence of an
independent set of size $r$ in $Q$ implies that $|V(Q)|\ge 2r+1$; if $Q$ is an
even cycle of length $2k$, then $|J_i\cap V(Q)|\le k-1$ for each color $i$
assigned to $Q$ by Step~2, so $r\le k-1$ and
\[
  |V(Q)|=2k\ge 2r+2\ge 2r+1.
\]
Hence whenever $Q$ is
a cycle, Theorem~\ref{thm:cris} gives a rainbow independent set of size $r$ for
these $r$ sets in $Q$. Taking the union of these rainbow independent sets over
all components of $G'$ receiving at least one color, together with the
representatives chosen for $A_1$ in the processed components, yields a rainbow
independent set of size $n-1$ in $G$. This proves Theorem~\ref{thm:d2}.

\section{Remarks}\label{sec:related}

In their survey on choice functions, Aharoni and
Briggs~\cite[Section~5]{AharoniBriggs2023} placed rainbow independent sets in
graphs of bounded maximum degree within a broader framework of selection
problems. For each integer $k\ge 1$, let $\mathcal{D}(k)$ denote the class of
finite simple graphs with maximum degree at most $k$.
Combining~\cite[Theorem~5.5]{ABKK2023} with Brooks' theorem
and~\cite[Theorem~4.1]{ABKK2023} (see~\cite[Section~5]{ABKK2023}) gives, for
all integers $k\ge 1$ and $1\le m\le n$,
\[
  \left\lceil\frac{k+1}{n-m+2}\right\rceil(m-1)+1
  \le f_{\mathcal{D}(k)}(n,m) \le k(m-1)+1.
\]
The lower bound is attained when $k=1$ for all
$1\le m\le n$~\cite[Theorem~5.2]{ABKK2023}, when $m\in\{1,2,3\}$ for every
$k\ge 1$~\cite[Theorems~5.6 and~5.7]{ABKK2023}, and, by
Corollary~\ref{cor:d2-full}, when $k=2$ for all $1\le m\le n$.

Aharoni et al.~\cite[Conjecture~5.3]{ABKK2023} (see
also~\cite[Conjecture~5.8]{AharoniBriggs2023}) conjectured that the lower bound
is attained for all parameters, namely that
\[
  f_{\mathcal{D}(k)}(n,m)=\left\lceil\frac{k+1}{n-m+2}\right\rceil(m-1)+1
  \qquad \text{for all } k\ge 1 \text{ and } 1\le m\le n.
\]

For every $k\ge 3$, however, the conjecture fails at $(n,m)=(2k,4)$.
Since $k+1\le 2k-2$, the conjecture predicts that
\[
  f_{\mathcal{D}(k)}(2k,4)=
  3\left\lceil\frac{k+1}{2k-2}\right\rceil+1=4.
\]
Let $G$ be the disjoint union of two copies of $K_{k,k}$, and let $A_i$ and
$B_i$ be the bipartition classes of the $i$th copy for $i=1,2$.
Consider the following four independent sets of size $2k$:
\[
  A_1\cup A_2,\qquad A_1\cup B_2,\qquad B_1\cup A_2,\qquad B_1\cup B_2.
\]
Every independent set $S$ in $G$ meets at most one bipartition class in
each copy. Thus, for each $i\in\{1,2\}$, we can choose a class
$X_i\in\{A_i,B_i\}$ disjoint from $S$. Then $X_1\cup X_2$ is one of the
four given sets and is disjoint from $S$. Since a rainbow independent set
of size four would have to meet all four sets, no such set exists. Hence
\[
  f_{\mathcal{D}(k)}(2k,4)\ge 5 \qquad \text{for every } k\ge 3.
\]

\begin{problem}\label{prob:bounded-degree}
Determine $f_{\mathcal{D}(k)}(n,m)$ for all integers $k\ge 3$ and
$1\le m\le n$.
\end{problem}

\section*{Acknowledgments}

This work was supported by the National Key Research and Development Program of China (2023YFA1010203), the National Natural Science Foundation of China (No.12471336).

We began studying these problems in May 2026 with the help of several GPT
models. Inspired by Kim and Lew's work on
claw-free graphs~\cite{KimLew2022}, we pursued a homological approach that
led to our first proof of Theorem~\ref{thm:cris}. In trying to simplify this
proof, which relied on algebraic topology, we arrived at the purely
combinatorial argument presented here, which we believe is easier to follow.
We verified every step of the proofs and take full responsibility for the
contents of this paper.

\end{document}